\documentclass[11pt,letterpaper]{amsart}
\usepackage{amsmath,amsthm,amssymb}
\usepackage[mathscr]{euscript}
\usepackage{microtype}
\usepackage{centernot}
\usepackage{enumitem}
\usepackage{needspace}
\usepackage[hmargin=3.5cm,top=3.2cm,bottom=2.5cm,footskip=24pt]{geometry}
\ifdefined\ReadingCopy
  \newcommand{\readingonly}[1]{#1}
  \newcommand{\compactonly}[1]{}
\else
  \newcommand{\readingonly}[1]{}
  \newcommand{\compactonly}[1]{#1}
\fi
\ifdefined\pdfgentounicode
  \input glyphtounicode
  \pdfglyphtounicode{integraltext}{222B}
  \pdfglyphtounicode{integraldisplay}{222B}
  \pdfglyphtounicode{summationtext}{2211}
  \pdfglyphtounicode{summationdisplay}{2211}
  \pdfglyphtounicode{tildewide}{02DC}
\fi
\usepackage{xcolor}
\usepackage{tikz-cd}
\definecolor{cadmiumgreen}{rgb}{0,.42,.24}
\usepackage[colorlinks,pdfencoding=auto,bookmarksnumbered=true,bookmarksdepth=3,citecolor=cadmiumgreen,
            linkcolor=blue,urlcolor=cyan,pdfstartview={FitV null}]{hyperref}
\usepackage[alphabetic,nobysame,lite]{amsrefs}

\theoremstyle{definition}
\newtheorem{definition}{Definition}[section]
\theoremstyle{plain}
\newtheorem*{conjectures}{Conjectures}
\newtheorem{proposition}[definition]{Proposition}
\newtheorem{theorem}{Theorem}
\renewcommand{\thetheorem}{\Alph{theorem}}
\newcommand{\readingdisplay}[1]{\readingonly{\[#1\]}\compactonly{$#1$}}
\newcommand{\spaceddisplays}{%
  \setlength{\abovedisplayskip}{11pt plus 2pt minus 3pt}%
  \setlength{\belowdisplayskip}{11pt plus 2pt minus 3pt}%
  \setlength{\abovedisplayshortskip}{6pt plus 1pt minus 2pt}%
  \setlength{\belowdisplayshortskip}{8pt plus 1pt minus 2pt}%
}
\newcommand{\ka}{K\"ahler}
\newcommand{\Q}{\mathbb Q}
\newcommand{\R}{\mathbb R}
\newcommand{\sT}{\mathscr T}
\newcommand{\Hdg}{\operatorname{Hdg}}
\definecolor{revisionorange}{RGB}{198,76,0}
\newenvironment{revision}{\ifdefined\MarkRevisions\color{revisionorange}\fi}{}
\newcommand{\anchorabove}[1]{%
  \raisebox{1.2em}[0pt][0pt]{\hypertarget{#1}{}}}
\newcommand{\conjectureitem}[3]{%
  \item[\anchorabove{statement.#1}\hyperlink{diagram.#1}{$(#2)$}]%
  \hyperlink{diagram.#1}{\textcolor{black}{\emph{#3}}}.\enspace\ignorespaces}
\newcommand{\statementcolor}{black}
\newcommand{\statementlink}[2]{\hyperlink{statement.#1}{\textcolor{\statementcolor}{#2}}}
\newcommand{\Hodge}{\statementlink{hc}{\mathrm{HC}}}
\newcommand{\HC}{\statementlink{prime}{\mathrm{HC}'}}
\newcommand{\HCplus}{\statementlink{plus}{\mathrm{HC}^{+}}}
\newcommand{\LHC}{\statementlink{lhc}{\mathrm{LHC}}}
\title[A note on Lorentzian currents and the Hodge conjecture]{A note on Lorentzian currents\\ and the Hodge conjecture}
\author{Farhad Babaee}
\address{School of Mathematics, University of Bristol}
\email{farhad.babaee@bristol.ac.uk}
\date{}
\hypersetup{pdftitle={A note on Lorentzian currents and the Hodge conjecture},
 pdfauthor={Farhad Babaee},pdfsubject={Equivalence of the two current formulations of the Hodge Conjecture}}
\begin{document}
\raggedbottom
\begin{abstract}
\begin{revision}
We introduce Lorentzian currents and prove that the Hodge Conjecture
holds precisely when every Lorentzian current of rational class is a weak
limit of rational algebraic cycles in that class. The proof combines
Demailly's equivalent version of the Hodge Conjecture for currents
with uniform stability of the mixed Hodge--Riemann relations near
powers of \ka{} forms.
\end{revision}%
\end{abstract}
\vspace*{-3.6\baselineskip}
\maketitle
\vspace{-2\baselineskip}

\setcounter{tocdepth}{1}
\tableofcontents
\vspace{-2.3\baselineskip}

\setlength{\parskip}{2pt plus 1pt minus 1pt}
\setlength{\abovedisplayskip}{8pt plus 2pt minus 3pt}
\setlength{\belowdisplayskip}{8pt plus 2pt minus 3pt}
\setlength{\abovedisplayshortskip}{4pt plus 1pt minus 2pt}
\setlength{\belowdisplayshortskip}{6pt plus 1pt minus 2pt}
\section{Introduction}\label{sec:statements}

Let $X$ be a connected smooth complex projective variety of dimension
$d=p+q$, with $p,q\ge0$.
\begin{revision}Recall that \emph{test forms} of degree $k$ on a manifold
are smooth $k$-forms with compact support. Since $X$ is compact,
the support condition is automatic.
A \emph{current} $\sT$ of dimension $k$ on $X$ is a continuous
$\mathbb C$-linear functional on the space of complex test $k$-forms on $X$,
endowed with the $C^\infty$ topology.
We say that $\sT$ is \emph{real} if it takes real values on real test forms,
or equivalently if $\langle\sT,\overline\varphi\rangle
=\overline{\langle\sT,\varphi\rangle}$ for every test form $\varphi$.
It is \emph{closed} if $d\sT=0$.

For $k=2p$, we identify the space of currents on $X$ of \emph{bidimension}
$(p,p)$ and \emph{bidegree} $(q,q)$ with the continuous dual of the space
of complex test forms of bidegree $(p,p)$.
If such a current $\sT$ is real and closed, we write
$\{\sT\}\in H^{q,q}(X,\R)$ for its cohomology class. For a rational $p$-cycle
$Z$ on $X$, we write $[Z]$ for its integration current and $\{[Z]\}$ for its class.
If $Z$ is effective, then $[Z]$ is strongly positive.
For the basic definitions of currents, see Demailly \cite{Dem12}.\end{revision}

Our definition of Lorentzian currents draws on the Lorentzian polynomials of Br\"and\'en and Huh
\cite{BH20} and their extension to cones by Br\"and\'en and Leake \cite{BL}.
\begin{revision}Condition~(ii) in Definition~\ref{def:lorentzian} has a toric precedent in \cite{BH17}*{proof of Proposition~5.9},
where Huh's tropical Laplacian represents $-Q$ on the invariant prime divisors.\end{revision}

\begin{definition}\label{def:lorentzian}
We call a real closed current $\sT$ of bidimension $(p,p)$ on $X$ \emph{Lorentzian} if the following
two conditions hold. By convention, an empty wedge product equals $1$.
\begin{enumerate}[label=\textup{(\roman*)},leftmargin=2em,topsep=5pt,itemsep=5pt,parsep=0pt]
\item For all \ka{} forms $L_1,\ldots,L_p$ on $X$, we have
      \[
        \int_X\sT\wedge L_1\wedge\cdots\wedge L_p\ge0.
      \]
\item If $p\ge2$, then for any \ka{} forms $L_1,\ldots,L_{p-2}$ on $X$, the symmetric pairing
\begin{revision}
\[
 Q(\alpha,\beta)=\int_X\sT\wedge L_1\wedge\cdots\wedge L_{p-2}\wedge\alpha\wedge\beta,
 \qquad \alpha,\beta\in H^{1,1}(X,\R),
\]
\end{revision}%
has at most one positive eigenvalue. We use \begin{revision}smooth representatives of $\alpha$ and $\beta$.\end{revision}
\end{enumerate}
\end{definition}

\noindent By Stokes' theorem, both conditions in Definition~\ref{def:lorentzian}
depend only on the cohomology class $\{\sT\}$. In particular, every real
exact current of bidimension $(p,p)$ on $X$ is Lorentzian.

\needspace{6\baselineskip}
\begin{conjectures}
\raisebox{1.2em}[0pt][0pt]{\pdfbookmark[2]{Conjectures}{statement.conjectures}}%
\begin{revision}Let $X$ be a connected smooth complex
projective variety of dimension $d=p+q$ for non-negative integers
$p,q$. Consider the following statements.\end{revision}
\begin{itemize}[leftmargin=3.95em,labelwidth=3.35em,labelsep=.6em,
                align=left,itemsep=4pt,topsep=1.5mm,parsep=0pt]
\conjectureitem{hc}{\mathrm{HC}}{The Hodge Conjecture}
\begin{revision}The \emph{rational Hodge group} in degree $2q$
\[
    \Hdg^q(X,\Q)=H^{2q}(X,\Q)\cap H^{q,q}(X)
\]
is spanned over $\Q$ by the classes $\{[Z]\}$ of $p$-dimensional
subvarieties $Z\subseteq X$.\end{revision}

\conjectureitem{prime}{\mathrm{HC}'}{Hodge Conjecture for currents}
For every real closed current $\sT$ of bidimension $(p,p)$ on $X$ whose class lies in the
real span of $\Hdg^q(X,\Q)$, there are signed rational $p$-cycles $Z_j$ with
$[Z_j]\longrightarrow\sT$ \begin{revision}weakly\end{revision}.

\conjectureitem{lhc}{\mathrm{LHC}}{Lorentzian Hodge Conjecture}
For every Lorentzian current $\sT$ of bidimension $(p,p)$ on $X$ with
$\{\sT\}\in\Hdg^q(X,\Q)$, there are rational $p$-cycles $Z_j$ such that
\[
       [Z_j]\longrightarrow\sT\ \text{\begin{revision}weakly\end{revision}},\qquad
       \{[Z_j]\}=\{\sT\}\quad(j\ge1).
\]

\conjectureitem{plus}{\mathrm{HC}^{+}}{Strong Hodge Conjecture for positive currents}
For every strongly positive closed current $\sT$ of bidimension $(p,p)$ on $X$ whose class
lies in the real span of $\Hdg^q(X,\Q)$, there are effective rational
$p$-cycles $Z_j$ with $[Z_j]\longrightarrow\sT$ \begin{revision}weakly\end{revision}.
\end{itemize}
\end{conjectures}

\smallskip
We have the following relations:
\par\smallskip\nopagebreak
{\centering
\renewcommand{\statementcolor}{blue}%
\newcommand{\arrowcite}[2]{\text{\strut\hyperlink{cite.#1}{\textcolor{cadmiumgreen}{#2}}}}%
\begin{revision}%
\begin{tikzcd}[
  column sep={9.6em,between origins}, row sep={3.9em,between origins},
  cells={minimum width=3.2em,inner xsep=.5em,inner ysep=.4em},
  arrows={line width=.62pt},
  labels={font=\footnotesize,inner sep=3pt}
]
  & &[-2.8em] \anchorabove{diagram.prime}\HC
      \arrow[dd,Leftrightarrow,"\text{Theorem~\ref{thm:main}}"{xshift=5pt}] \\
  \anchorabove{diagram.plus}\HCplus
      \arrow[r,Rightarrow,shift left=2.3,"\arrowcite{Dem82}{Demailly 1982}"]
  & \anchorabove{diagram.hc}\Hodge
      \arrow[l,Rightarrow,shift left=2.3,
             "\arrowcite{BH17}{Babaee--Huh 2017}"{yshift=-1pt},
             "\rule{.85em}{.85pt}"{anchor=center,rotate=60}]
      \arrow[ur,Leftrightarrow,"\arrowcite{Dem}{Demailly 2011}"{sloped}]
      \arrow[dr,Leftrightarrow,dashed]
  & \\
  & & \anchorabove{diagram.lhc}\LHC
\end{tikzcd}%
\end{revision}
\par}

\begin{theorem}\label{thm:main}
\raisebox{1.2em}[0pt][0pt]{\pdfbookmark[2]{Theorem \thetheorem. Equivalence of HC′ and LHC}{statement.theorema}}%
For every $X$, $p$ and $q$ as above, we have
\[
  \HC \iff \LHC.
\]
\end{theorem}

\begin{revision}
\noindent
The key to Theorem~\ref{thm:main} is Theorem~\ref{thm:basis}\textup{(i)}, which
establishes the stability of the mixed Hodge--Riemann relations at $\omega^q$,
uniformly in the remaining \ka{} forms. For a \ka{} form $\omega$
and a real form $\Phi$ on $X$, we set
\[
 \|\Phi\|_{C^0,\omega}:=\sup_{x\in X}|\Phi(x)|_\omega,
 \quad\text{where $|\cdot|_\omega$ is induced by the metric $g_\omega(u,v)=\omega(u,Jv)$.}
\]

\begin{theorem}\label{thm:basis}
\raisebox{1.2em}[0pt][0pt]{\pdfbookmark[2]{Theorem \thetheorem. Uniform stability and a Lorentzian basis}{statement.theoremb}}%
Let $\omega$ be a \ka{} form on $X$.
\begin{enumerate}[label=\textup{(\roman*)},leftmargin=2em,topsep=5pt,itemsep=5pt,parsep=0pt,midpenalty=10000]
\item In the space of smooth real closed $(q,q)$-forms on~$X$, the open ball
\[
 B_{\varepsilon_q}(\omega^q)
 =\bigl\{\Psi : \|\Psi-\omega^q\|_{C^0,\omega}<\varepsilon_q\bigr\},
 \qquad \varepsilon_q=\frac{q!}{2},
\]
consists entirely of Lorentzian forms. For $p\ge2$, the pairing in
Definition~\ref{def:lorentzian}\textup{(ii)} has signature $(1,h^{1,1}(X)-1)$
throughout this ball, independently of $L_1,\ldots,L_{p-2}$.

\item The space $\Hdg^q(X,\Q)$ admits a $\Q$-basis
$\{\Psi_1\},\ldots,\{\Psi_r\}$, where each $\Psi_i$ is a smooth Lorentzian $(q,q)$-form on $X$.
\end{enumerate}
\end{theorem}
\end{revision}

\readingonly{%
  \setlength{\parskip}{6pt plus 1pt minus 1pt}%
  \spaceddisplays
}

\section{Examples and non-examples}\label{sec:examples}

\subsection{Integration currents}\label{subsec:integration}
Let $V\subseteq X$ be an irreducible subvariety of dimension $p$.
Then $[V]$ is Lorentzian. Positivity gives Definition~\ref{def:lorentzian}(i).
\readingonly{\par}%
For~(ii), assume $p\ge2$.
We choose a resolution $\nu:\widetilde V\to V\subseteq X$ with
$\widetilde V$ smooth and projective. Since \readingdisplay{[V]=\nu_*1_{\widetilde V},}
we obtain, using smooth representatives of $\alpha$ and $\beta$,
\begin{revision}
\[
 Q(\alpha,\beta)=\int_{\widetilde V}
   \nu^*\bigl(L_1\wedge\cdots\wedge L_{p-2}\wedge\alpha\wedge\beta\bigr),
 \qquad \alpha,\beta\in H^{1,1}(X,\R).
\]
\end{revision}%
We fix a \ka{} form $\omega$ on $\widetilde V$ and replace each
$\nu^*L_i$ by the \ka{} form
\readingonly{\[
  \nu^*L_i+\varepsilon\omega\quad\text{for }\varepsilon>0.
\]}\compactonly{$\nu^*L_i+\varepsilon\omega$ for $\varepsilon>0$.}
By the mixed Hodge--Riemann relations of Dinh and Nguy\^en
\cite{DN}*{Theorem~A}, the resulting pairing on $H^{1,1}(\widetilde V,\R)$
has one positive eigenvalue. Pulling the pairing back by $\nu^*$ and
letting $\varepsilon\to0^+$ gives at most one positive eigenvalue for $Q$.
\begin{revision}In Dinh's terminology, $\{[V]\}$ is a weak Hodge--Riemann class
\cite{Din12}*{Definition~2.3 and Proposition~2.5}.
\readingonly{\par}%
The mixed Hodge--Riemann relations also show that a wedge product of $q$
\ka{} forms on $X$ is Lorentzian.\end{revision}

\begin{revision}
\subsection{Weak convergence}\label{subsec:weak}
Suppose that $\sT_j\longrightarrow\sT$ weakly on $X$, where each $\sT_j$
is a Lorentzian current of bidimension $(p,p)$. Then $\sT$ is Lorentzian. Indeed, $\sT$ is
real and closed, and Definition~\ref{def:lorentzian}(i) passes to the limit.
\readingonly{\par}%
For $p\ge2$, we fix \ka{} forms $L_1,\ldots,L_{p-2}$. For smooth representatives
of $\alpha,\beta\in H^{1,1}(X,\R)$, we have
\[
 Q_{\sT_j}(\alpha,\beta)
 =\int_X\sT_j\wedge L_1\wedge\cdots\wedge L_{p-2}\wedge\alpha\wedge\beta
 \longrightarrow Q_{\sT}(\alpha,\beta).
\]
In a fixed basis, the matrices of these pairings converge entrywise.
By continuity of the eigenvalues, $Q_{\sT}$ has at most one positive
eigenvalue. We check~(ii) for each tuple separately, so we need no
uniform estimate in the $L_i$.

For $p\ge2$, Hu and Xiao \cite{HX}*{Definition~3.1} require strictly positive
mixed intersections in~(i) and \emph{exactly one} positive eigenvalue in~(ii).
Under strict positivity the definitions agree, since $Q_{\sT}(\omega,\omega)>0$ for every
\ka{} form $\omega$. To include weak limits, we allow equality in~(i) and
require \emph{at most one} positive eigenvalue in~(ii). Indeed, for $V$ as in
\S\ref{subsec:integration}, $j^{-1}[V]\longrightarrow0$ weakly and the
positive eigenvalue of $j^{-1}Q_{[V]}$ tends to zero.
\end{revision}

\needspace{8\baselineskip}
\subsection{Matroidal tropical currents}\label{subsec:matroidal}
Assume $p\geq 2$.
Let $M$ be a loopless matroid of rank $p+1$ on a finite set $E$.
On the torus $T_E=(\mathbb C^*)^E/\mathbb C^*$ the fine Bergman fan
$B(M)$ with unit weights defines a positive closed tropical current $\sT_M$ of bidimension $(p,p)$
\begin{revision}by the construction in the author's thesis \cite{Thesis}*{Definition~3.1.4}.
We use $z\mapsto-\log|z|$ in each coordinate as in \cite{BH17}*{\S2.1}.\end{revision}
Over the relative interior of each maximal cone we integrate over complex
leaves against Haar measure.
\readingonly{\par}%
Every flag of nonempty proper flats is a flag of nonempty proper subsets of $E$.
\begin{revision}Thus $B(M)$ is a subfan of the permutohedral fan \cite{AHK}*{\S2 and Definition~3.2}
and is compatible with it
\cite{BH17}*{Definition~4.5}. Subdivision leaves $\sT_M$ unchanged
\cite{BH17}*{Proposition~2.4}.\end{revision}

By \cite{BH17}*{Theorem~4.7},
the trivial extension $\overline{\sT}_M$ to the permutohedral
variety $X_E$ has class $\Delta_M$, the Bergman class of $M$. Let
\[
 \rho:H^{1,1}(X_E,\R)\to A^1(M)_\R
\]
be the restriction map to the
Chow ring of $M$.

The degree formula
\cite{AHK}*{Definition~5.9} gives
\begin{revision}
\[
\begin{aligned}
 Q(\alpha,\beta) &= \int_{X_E}\overline{\sT}_M\wedge L_1\wedge\cdots\wedge L_{p-2}\wedge\alpha\wedge\beta\\
        &= \deg_M\!\big(\rho(\{L_1\})\cdots\rho(\{L_{p-2}\})\rho(\alpha)\rho(\beta)\big),
\end{aligned}
\qquad \alpha,\beta\in H^{1,1}(X_E,\R).
\]
\end{revision}%
\begin{revision}The classes $\rho(\{L_i\})$ are ample \cite{AHK}*{Proposition~4.4(1)}.
The mixed Hodge--Riemann relations \cite{AHK}*{Theorem~8.9(2)} give one positive
eigenvalue on $A^1(M)_\R$. Pullback by $\rho$ gives at most one on $H^{1,1}(X_E,\R)$.
Thus $\overline{\sT}_M$ is Lorentzian whether or not $M$ is realisable.

On the smooth projective toric variety $X_E$, $\Hodge$ holds and
$\Delta_M$ is represented by a $p$-cycle $Z_M$ with integer coefficients
\cite{FS}*{Theorem~2.1}.\end{revision} Demailly's theorem
\cite{Dem}*{Theorem~14.40} and Theorem~\ref{thm:main} give $\LHC$ on $X_E$.
\readingonly{\par}%
We apply $\LHC$ to $\overline{\sT}_M$ to obtain rational $p$-cycles
$Z_j$ with $\{[Z_j]\}=\Delta_M$ for every $j$. We write \readingdisplay{Z_j-Z_M=A_j-B_j,}
where $A_j$ and $B_j$ are effective rational $p$-cycles. Then
\[
 [Z_M]+[A_j]-[B_j]\longrightarrow\overline{\sT}_M,
 \qquad \{[A_j]\}=\{[B_j]\}.
\]
Each $[Z_j]$ is Lorentzian since both conditions in
Definition~\ref{def:lorentzian} depend only on the cohomology class.

\needspace{8\baselineskip}
\begin{revision}
\subsection{Dynamical tropicalisation}\label{subsec:dynamic}
Let $V\subseteq(\mathbb C^*)^d$ be an irreducible subvariety of dimension $p$.
We choose a smooth projective toric variety $X_\Sigma$ compatible with $V$,
that is, for each $\sigma\in\Sigma$, the intersection of the closure
$\overline V$ with the torus orbit $\mathcal O_\sigma$ is either empty or
of pure dimension $p-\dim\sigma$. By Tevelev \cite{Tev}*{Lemma~2.2} and
Sturmfels--Tevelev \cite{ST}*{Proposition~3.9}, the tropicalisation
$\operatorname{Trop}_0(V)$ with respect to the trivial valuation is the
support of a subfan of $\Sigma$.

For each integer $m\ge1$, let $\Phi_m:X_\Sigma\to X_\Sigma$ extend the power map
\[
 (z_1,\ldots,z_d)\longmapsto(z_1^m,\ldots,z_d^m).
\]
By the author's dynamical tropicalisation theorem \cite{DynTrop}*{Definition~5.6 and Theorem~B},
\[
 \sT_m:=\frac{1}{m^q}\Phi_m^*[\overline V]
 \longrightarrow\overline{\sT}_{\operatorname{Trop}_0(V)}
 \qquad\text{weakly on }X_\Sigma\quad(m\to\infty),
\]
where $q=d-p$ and the bar over $\sT$ denotes extension by zero from the torus.

The classes of torus-invariant prime divisors $D$ generate the cohomology ring
\cite{BH17}*{\S4.1}. Since $\Phi_m^*D=mD$, we have
\readingdisplay{\Phi_m^*=m^q\,\mathrm{id}\ \text{on }H^{q,q}(X_\Sigma,\R).}
Hence $\{\sT_m\}=\{[\overline V]\}$ for every $m$.
Since $[\overline V]$ is Lorentzian by \S\ref{subsec:integration}, so is
each $\sT_m$, even if $\Phi_m^{-1}(\overline V)$ is reducible.
By \S\ref{subsec:weak}, the limit $\overline{\sT}_{\operatorname{Trop}_0(V)}$
is Lorentzian. By weak continuity of the cohomology class assignment,
it also has class $\{[\overline V]\}$.

\subsection{A family of non-examples}\label{subsec:nonexamples}
The author and Huh \cite{BH17}*{Theorem~1.1} constructed a strongly
positive closed tropical current $\sT$ of bidimension $(2,2)$ and integral class on a
smooth projective toric fourfold $X$. For the torus-invariant prime
divisors $D_i$ of $X$, Huh's tropical Laplacian
\[
 -\bigl(Q(\{[D_i]\},\{[D_j]\})\bigr)_{i,j}
\]
has three negative eigenvalues \cite{BH17}*{proof of Theorem~5.1}. Since the classes $\{[D_i]\}$ span $H^{1,1}(X,\R)$, $Q$
has three positive eigenvalues. Thus $\sT$ is not Lorentzian.

Since $\Hodge$ holds on $X$ \cite{FS}, Demailly's theorem
\cite{Dem}*{Theorem~14.40} gives $\HC$. Thus we can approximate $\sT$
weakly by signed rational $2$-cycles. No sequence of effective $2$-cycles
can do so, even with real coefficients. Indeed, $\sT$ spans an extremal
ray of the cone of strongly positive closed currents. If such a sequence
existed, we could approximate $\sT$ by positive multiples of integration
currents over irreducible surfaces \cite{BH17}*{Proposition~5.10}.
By \S\ref{subsec:integration} and~\S\ref{subsec:weak}, this would make $\sT$
Lorentzian, a contradiction. Thus
$\Hodge\nRightarrow\HCplus$, answering Demailly's question
\cite{Dem}*{Remark~14.43}.
See also a family of such examples in
\cite{AB}*{proof of Theorem~C}.\end{revision}

\needspace{8\baselineskip}
\section{Proof of Theorem~A}\label{sec:equivalence}

\begin{revision}
\noindent
\mbox{\color{black}\bfseries\boldmath$(\HC\Rightarrow\LHC)$.}\enspace
Fix any real closed current $\sT$ of bidimension $(p,p)$ on $X$ with
$\{\sT\}\in\Hdg^q(X,\Q)$. This direction uses no Lorentzian
hypothesis. By Demailly's theorem \cite{Dem}*{Theorem~14.40},
$\HC$ gives $\Hodge$, so we fix rational $p$-cycles $W_1,\ldots,W_r$
whose cohomology classes form a $\Q$-basis of $\Hdg^q(X,\Q)$.

By $\HC$ we choose rational $p$-cycles $C_j$ such that
\readingdisplay{[C_j]\longrightarrow\sT\ \text{weakly}.}
By continuity of
the cohomology class assignment, $\{[C_j]\}-\{\sT\}\to0$. In this basis we have
\[
       \{[C_j]\}-\{\sT\}=\sum_{i=1}^r a_{ij}\{[W_i]\},
       \qquad a_{ij}\in\Q,\quad a_{ij}\longrightarrow0
       \quad\text{for each }i.
\]
We correct $C_j$ by setting
\[
 Z_j=C_j-\sum_{i=1}^r a_{ij}W_i.
\]
Then $\{[Z_j]\}=\{\sT\}$ for every $j$. Since the currents $[W_i]$
are fixed, the correction tends weakly to zero. Thus
$[Z_j]\longrightarrow\sT$ weakly.

\medskip\noindent
\mbox{\color{black}\bfseries\boldmath$(\LHC\Rightarrow\HC)$.}\enspace
By Theorem~\ref{thm:basis}\textup{(ii)} we choose smooth Lorentzian
$(q,q)$-forms $\Psi_1,\ldots,\Psi_r$ whose classes form a
$\Q$-basis of $\Hdg^q(X,\Q)$. We apply $\LHC$ to each $\Psi_i$
and take one rational cycle $Z_i$ from each sequence.
We use only the equality $\{[Z_i]\}=\{\Psi_i\}$, so convergence
plays no role. Thus a rational Hodge basis is algebraic, proving
$\Hodge$. Demailly's theorem \cite{Dem}*{Theorem~14.40} gives $\HC$.

In both $\HC$ and $\LHC$ it suffices to consider smooth forms.
We used $\LHC$ only for the $\Psi_i$. For $\HC$, we approximate them by rational cycles.
Recall from linear algebra that the determinant is continuous, so nearby cycle classes
still form a basis, proving $\Hodge$.\qed

\section{Proof of Theorem~B}\label{sec:basis}

Let us first explain the strategy of the proof. We prove the pointwise version of
Theorem~\ref{thm:basis}\textup{(i)} by induction on the dimension.
Proposition~\ref{prop:base} establishes the base case, and
Proposition~\ref{prop:mixed} provides the induction step.
Finally, Proposition~\ref{prop:primitive} allows us to pass from the pointwise
signature condition to the corresponding condition on cohomology.
For \textup{(ii)}, we choose $\omega$ in a very ample class and perturb $\omega^q$
in rational Hodge directions.

Let $(E,\omega_E)$ be a Hermitian vector space of complex dimension $n$.
When $n\ge2$, each real $(n-2,n-2)$-form $M$ on $E$ defines a pairing
\[
 Q_M(\alpha,\beta)=\frac{M\wedge\alpha\wedge\beta}{\omega_E^n}
 \qquad\text{for real $(1,1)$-forms $\alpha,\beta$ on $E$.}
\]

\setlength{\parskip}{4pt plus 1pt minus 1pt}
\spaceddisplays
\needspace{8\baselineskip}
\begin{proposition}[Positivity and the base case]\label{prop:base}
\raisebox{1.2em}[0pt][0pt]{\pdfbookmark[2]{Proposition \theproposition. Positivity and the base case}{basis.base}}%
Let $\Phi$ be a real $(q,q)$-form on $E$ with $q\le n$ and
$|\Phi-\omega_E^q|_{\omega_E}<q!/2$.
For $0\le k\le n-q$ and positive definite $(1,1)$-forms $L_1,\ldots,L_k$ on $E$,
we have on every complex $(q+k)$-plane
\[
 \Phi\wedge L_1\wedge\cdots\wedge L_k
 \ \ge\ \tfrac12\omega_E^q\wedge L_1\wedge\cdots\wedge L_k>0 .
\]
If $q=n-2$, the pairing $Q_\Phi$ has signature $(1,n^2-1)$.
\end{proposition}

\begin{proof}
\emph{Step 1.}
On a complex $q$-plane $F$, Wirtinger's equality \cite{Dem12}*{III, (1.25)} gives
\[
 \omega_E^q|_F=q!\,dV_F .
\]
Note that Demailly uses $2\omega_E$ for our metric. Since restriction cannot increase the norm,
the form $\Phi-\nobreak\tfrac12\omega_E^q$ is weakly positive. Wedging with each $L_i$
preserves weak positivity \cite{Dem12}*{III, Proposition~1.11}.

\medskip\noindent
\emph{Step 2.}
Assume $n\ge q+2$. Let $\alpha$ be a real $(1,1)$-form on $E$.
Since $\omega_E$ is nondegenerate, there is a unique real linear map
$U:E\to E$ such that
\[
 \alpha(\xi,\eta)=\omega_E(U\xi,\eta)
 \qquad\text{for all real vectors }\xi,\eta\in E.
\]
Since $\alpha$ is of type $(1,1)$, $U$ commutes with the complex structure $J$
and $g_{\omega_E}(U\xi,\eta)=\alpha(\xi,J\eta)$ is symmetric in $\xi,\eta$.
Thus the matrix of $U$ in a unitary basis is Hermitian.
For example, $\alpha=\omega_E$ corresponds to $U=I$.

\medskip\noindent
\emph{Step 3.}
We diagonalise $U$ in a unitary basis. Its eigenvalues
$\lambda_1,\ldots,\lambda_n$ are real. In the corresponding real coordinates $x_j,y_j$,
we set $h_j=dx_j\wedge dy_j$. Then
\[
 \omega_E=\sum_{j=1}^n h_j,\qquad
 \alpha=\sum_{j=1}^n\lambda_j h_j.
\]
Since the $h_j$ are orthonormal, $|\alpha|^2=\sum_j\lambda_j^2=\operatorname{tr}(U^2)$.
This sum is positive for $U\ne0$ since at least one eigenvalue is nonzero.

We have $h_i\wedge h_i=0$ and $h_i\wedge h_j=h_j\wedge h_i$, so
\[
 \alpha\wedge\alpha=2\sum_{i<j}\lambda_i\lambda_j\,h_i\wedge h_j.
\]
For a term in $\omega_E^{n-2}\wedge h_i\wedge h_j$ to be nonzero,
the first $n-2$ factors must supply the remaining indices exactly once.
All $(n-2)!$ orders give the same term. Hence
\[
 \begin{aligned}
 \omega_E^{n-2}\wedge\alpha\wedge\alpha
 &=2(n-2)!\left(\sum_{i<j}\lambda_i\lambda_j\right)\,h_1\wedge\cdots\wedge h_n,\\
 \omega_E^n&=n!\,h_1\wedge\cdots\wedge h_n.
 \end{aligned}
\]
Dividing, we obtain
\[
 Q_{\omega_E^{n-2}}(\alpha,\alpha)
 =\frac{2\sum_{i<j}\lambda_i\lambda_j}{n(n-1)}
 =\frac{(\operatorname{tr}U)^2-\operatorname{tr}(U^2)}{n(n-1)}.
\]

\medskip\noindent
\emph{Step 4.}
Set $q=n-2$ and $\Delta=\Phi-\omega_E^q$. We expand $\Delta$ in the orthonormal basis of $2q$-fold wedges of
$dx_1,dy_1,\ldots,dx_n,dy_n$ with the natural ordering.
For $i<j$, we define $\mu_{ij}$ by
\[
 \Delta\wedge h_i\wedge h_j=\mu_{ij}\,h_1\wedge\cdots\wedge h_n.
\]
For example, when $n=4$, $\mu_{13}$ is the
coefficient of $h_2\wedge h_4=dx_2\wedge dy_2\wedge dx_4\wedge dy_4$.
By orthonormality, $\sum_{i<j}\mu_{ij}^2\le|\Delta|^2$.

By Cauchy--Schwarz and $2\sum_{i<j}\lambda_i^2\lambda_j^2\le(\sum_i\lambda_i^2)^2=|\alpha|^4$,
we obtain for $\alpha\ne0$
\[
 |Q_\Delta(\alpha,\alpha)|
 =\frac{2}{n!}\left|\sum_{i<j}\mu_{ij}\lambda_i\lambda_j\right|
 \le\frac{\sqrt2}{n!}|\Delta|\sum_i\lambda_i^2
 =\frac{\sqrt2}{n!}|\Delta|\,|\alpha|^2.
\]

By Step~3, $Q_{\omega_E^q}(\alpha,\alpha)=-|\alpha|^2/(n(n-1))$ when $\operatorname{tr}U=0$.
Since $|\Delta|<q!/2$ and $n!=n(n-1)q!$, the estimate above shows that
$Q_\Phi=Q_{\omega_E^q}+Q_\Delta$ is negative definite on this hyperplane of
dimension $n^2-1$. Step~1 gives $Q_\Phi(\omega_E,\omega_E)\ge\tfrac12$, so
$Q_\Phi$ has signature $(1,n^2-1)$.
\end{proof}

\needspace{8\baselineskip}
\begin{proposition}[Induction step]\label{prop:mixed}
\raisebox{1.2em}[0pt][0pt]{\pdfbookmark[2]{Proposition \theproposition. Induction step}{basis.mixed}}%
Let $n\ge3$ and let $N$ be a real $(n-3,n-3)$-form on $E$.
Assume that $Q_{N|_H}$ has signature $(1,(n-1)^2-1)$ on every complex
hyperplane $H\subseteq E$. For any positive definite $(1,1)$-form $L$ on $E$,
set $M:=N\wedge L$. Then $Q_M$ has signature $(1,n^2-1)$.
\end{proposition}

\begin{proof}
We adapt Timorin's argument \cite{Tim} (see also \cite{Xiao}*{Lemma~3.3}).
To prove that $Q_M$ has the required signature, we show that no eigenvalue
vanishes along a path $Q_{M_t}$ ending at $Q_M$. Since the eigenvalues vary
continuously with $t$, none can change sign.

\medskip\noindent
\emph{Step 1.}
We choose a basis $\theta^1,\ldots,\theta^n$ of the complex dual
$E^*=\operatorname{Hom}_{\mathbb C}(E,\mathbb C)$ such that $L=\sum_j \ell_j$
with $\ell_j=\mathrm i\,\theta^j\wedge\overline{\theta^j}$. For $0\le t\le1$ set
\[
 L_t=\ell_1+\ell_2+\ell_3+t\sum_{j=4}^n \ell_j=\sum_j a_j(t)\ell_j,\qquad
 M_t=N\wedge L_t,\qquad M_1=M .
\]
Write $H_j=\ker\theta^j$ and denote restrictions to $H_j$ by a subscript $j$.
Since wedging with $\ell_j$ keeps only the restriction to $H_j$, we have
\[
 Q_{M_t}(\alpha,\beta)=\sum_j a_j(t)c_j Q_{N_j}(\alpha_j,\beta_j),
 \qquad c_j=\frac{\omega_E^{n-1}\wedge \ell_j}{\omega_E^n}>0 .
\]

\medskip\noindent
\emph{Step 2.}
On $H_j$ the forms $\mathrm i\,\xi\wedge\bar\xi$ with $0\ne\xi\in H_j^*$
form a connected set of nonzero null vectors for $Q_{N_j}$, since their
wedge squares vanish. In coordinates where the quadratic form is $s^2-|u|^2$,
$s$ has constant sign on this set. We choose it positive and rescale two
nonproportional such forms to $(1,u)$ and $(1,v)$. Then $|u|=|v|=1$ and $u\ne v$, so
\[
 Q_{N_j}((1,u),(1,v))=1-u\cdot v=\tfrac12|u-v|^2>0 .
\]
Even at $t=0$, $R_j:=L_t|_{H_j}$ has at least two independent summands, so $Q_{N_j}(R_j,R_j)>0$.

\medskip\noindent
\emph{Step 3.}
Suppose $Q_{M_t}(\alpha,\ell_j)=0$ whenever $a_j(t)>0$. For such $j$, restricting to $H_j$ gives
\[
 0=Q_{M_t}(\alpha,\ell_j)=c_j Q_{N_j}(\alpha_j,R_j).
\]
By the signature hypothesis, $Q_{N_j}$ is negative definite on $R_j^\perp$.
Thus $Q_{M_t}(\alpha,\alpha)\le0$, with equality only if $\alpha_1=\alpha_2=\alpha_3=0$.
Restriction to $H_j$ deletes row and column $j$, so each entry survives on
some $H_j$ with $j\le3$. Hence equality forces $\alpha=0$, and $\ker Q_{M_t}=0$ for all $t$.

\medskip\noindent
\emph{Step 4.}
Set $W=\operatorname{span}_{\R}(\ell_1,\ell_2,\ell_3)$. By Step~3, $Q_{M_0}$ is negative definite on $W^\perp$.
On $W$ its matrix has zero diagonal and all off-diagonal entries equal to
\[
 a=(N\wedge \ell_1\wedge \ell_2\wedge \ell_3)/\omega_E^n>0.
\]
Its eigenvalues are $2a,-a,-a$. Thus $Q_{M_0}$ has signature $(1,n^2-1)$.
No eigenvalue vanishes along the path, so $Q_M$ has the same signature.
\end{proof}

\medskip
\noindent
The following consequence of Ross and Toma
\cite{RT}*{Corollary~5.4 and Proposition~5.5} explains the last step in the
proof of Theorem~\ref{thm:basis}\textup{(i)}. For completeness, we include their brilliant argument,
adapted to our setting with $\omega_0=\omega$.

Recall that a class $\{\alpha\}\in H^{1,1}(X,\R)$ is \emph{primitive} with respect
to $(\Omega,\omega)$ if it is orthogonal to $\{\omega\}$ for the pairing induced
by $\Omega$, that is, if $\int_X\Omega\wedge\omega\wedge\alpha=0$.
\par\nopagebreak
\begin{proposition}[From pointwise to cohomological signature]\label{prop:primitive}
\raisebox{1.2em}[0pt][0pt]{\pdfbookmark[2]{Proposition \theproposition. From pointwise to cohomological signature}{basis.primitive}}%
Let $d\ge2$ and let $\omega$ be a \ka{} form on $X$.
Let $\Omega$ be a smooth real closed $(d-2,d-2)$-form
that is strictly weakly positive. For each $x\in X$, assume that the pairing
$Q_\Omega$ on real $(1,1)$-forms at $x$ has signature $(1,d^2-1)$.
Then for every smooth real closed $(1,1)$-form $\alpha$ on $X$, we have
\[
 \int_X\Omega\wedge\omega\wedge\alpha=0
 \quad\Longrightarrow\quad
 \int_X\Omega\wedge\alpha\wedge\alpha\le0,
\]
with equality only if $\{\alpha\}=0$.
In particular, the pairing induced by $\Omega$ on $H^{1,1}(X,\R)$ has signature
$(1,h^{1,1}(X)-1)$.
\end{proposition}

\begin{proof}
\emph{Step 1.}
Fix $x\in X$.
Strict weak positivity of $\Omega$ gives $\Omega\wedge\omega^2>0$,
so $Q_\Omega(\omega,\omega)>0$ at $x$.
By the signature hypothesis, $Q_\Omega$ is negative definite on the
orthogonal complement of $\omega$. Hence
\[
 (\Omega\wedge\omega\wedge\alpha)(x)=0
 \quad\Longrightarrow\quad
 (\Omega\wedge\alpha\wedge\alpha)(x)\le0,
\]
with equality if and only if $\alpha=0$ at $x$.

\medskip\noindent
\emph{Step 2.}
Clearly,
\[
 \int_X\Omega\wedge\omega\wedge\alpha=0
 \quad\centernot{\Longrightarrow}\quad
 \Omega\wedge\omega\wedge\alpha=0\ \text{for every }x\in X.
\]
To apply Step~1, we need a smooth real closed $(1,1)$-form $\widetilde\alpha$ such that
\[
 \{\widetilde\alpha\}=\{\alpha\}
 \qquad\text{and}\qquad
 \Omega\wedge\omega\wedge\widetilde\alpha=0
 \quad\text{for each }x\in X.
\]
We seek a representative of the form
\[
 \widetilde\alpha=\alpha+\mathrm i\partial\bar\partial\varphi.
\]
It therefore suffices to find a smooth real solution $\varphi$ of
\[
 \Omega\wedge\omega\wedge\mathrm i\partial\bar\partial\varphi
       =-\Omega\wedge\omega\wedge\alpha.
\]
We now show that such a solution exists since $\int_X(-\Omega\wedge\omega\wedge\alpha)=0$.

\needspace{8\baselineskip}
\medskip\noindent
\emph{Step 3.}
Put $\eta:=\Omega\wedge\omega$. We define the distribution $\mathcal L_\eta f$
by its action on test functions $g$,
\[
 \langle\mathcal L_\eta f,g\rangle
 :=\int_X g\,\mathrm i\partial\bar\partial f\wedge\eta,
 \qquad f,g\in C^\infty(X,\R).
\]
Since $d\eta=0$, integration by parts gives
\[
 \langle\mathcal L_\eta f,g\rangle
 =-\int_X\mathrm i\,\partial f\wedge\bar\partial g\wedge\eta
 =\langle\mathcal L_\eta g,f\rangle .
\]
If $\mathcal L_\eta f=0$, taking $g=f$ gives $df=0$ by strict positivity of $\eta$.
Since $X$ is connected, we obtain that the kernel of $\mathcal L_\eta$
consists of constant functions.

\medskip\noindent
\emph{Step 4.}
Consider the operator $Pf:=\mathcal L_\eta f/\omega^d$ on $C^\infty(X,\R)$.
\begin{itemize}[leftmargin=1.5em,topsep=6pt,itemsep=5pt,parsep=0pt]
\item $P$ is symmetric in $L^2(X,\omega^d)$ by the integration by parts formula above.
\item $P$ is elliptic. Its matrix of second-order coefficients is positive definite since
\[
 \mathrm i\,\xi\wedge\bar\xi\wedge\eta>0
 \quad\text{for each }x\in X\text{ and }0\ne\xi\in(T_x^{1,0}X)^*.
\]
\end{itemize}
Since $X$ is compact, \cite{Dem12}*{VI, Corollary~2.4(ii)} gives the $L^2$-orthogonal decomposition
\[
 C^\infty(X,\R)=P(C^\infty(X,\R))\oplus\ker P^*.
\]
Here $P^*$ is the formal adjoint of $P$. By symmetry, $P^*=P$, so
$\ker P^*=\ker\mathcal L_\eta=\R$. Thus every smooth function $h$ can be
written as $h=P\varphi+c$ for some smooth function $\varphi$ and constant $c$.
By Stokes' theorem, $P\varphi$ has mean zero with respect to $\omega^d$
for every smooth $\varphi$.

\medskip\noindent
\emph{Step 5.}
Suppose now that $h$ has mean zero. Integrating gives
\[
 0=\int_X h\,\omega^d
 =\underbrace{\int_X P\varphi\,\omega^d}_{=0}
 +c\int_X\omega^d.
\]
Hence $c=0$ and $h=P\varphi$. This proves that
\[
 \operatorname{Im}P
 =\left\{h\in C^\infty(X,\R):\int_X h\,\omega^d=0\right\}.
\]
The equation $\mathcal L_\eta\varphi=-\alpha\wedge\eta$ is equivalent to
$P\varphi=-(\alpha\wedge\eta)/\omega^d$. It therefore has a smooth solution
exactly when $\int_X\alpha\wedge\eta=0$.

\medskip\noindent
\emph{Step 6.}
For each $x\in X$, Step~1 gives
$\Omega\wedge\widetilde\alpha\wedge\widetilde\alpha\le0$.
Since $\{\widetilde\alpha\}=\{\alpha\}$ and $\Omega$ is closed,
Stokes' theorem gives
\[
 \int_X\Omega\wedge\alpha\wedge\alpha
 =\int_X\Omega\wedge\widetilde\alpha\wedge\widetilde\alpha\le0 .
\]
Equality forces $\widetilde\alpha$ to vanish everywhere, so $\{\alpha\}=0$.
Since $\int_X\Omega\wedge\omega^2>0$, the pairing on cohomology has
signature $(1,h^{1,1}(X)-1)$.
\end{proof}

\needspace{6\baselineskip}
\begin{proof}[Proof of Theorem~\ref{thm:basis}\textup{(i)}]
\raisebox{1.2em}[0pt][0pt]{\pdfbookmark[2]{Proof of Theorem B(i). Uniform stability}{basis.cohomology}}%
We apply Proposition~\ref{prop:base} with $k=p$ on each $T_x^{1,0}X$ and integrate
over $X$ to obtain Definition~\ref{def:lorentzian}(i). This settles $p\le1$.

Assume $p\ge2$. We fix \ka{} forms $L_1,\ldots,L_{p-2}$ on $X$ and set
\[
 \Omega:=\Psi\wedge L_1\wedge\cdots\wedge L_{p-2}.
\]
The form $\Omega$ is closed and, by Proposition~\ref{prop:base} with $k=p-2$,
strictly weakly positive.

We fix $x\in X$. Since restriction cannot increase the norm, Proposition~\ref{prop:base}
applies to $\Psi$ on every $(q+2)$-plane in $T_x^{1,0}X$. For $k=1,\ldots,p-2$,
we apply Proposition~\ref{prop:mixed} on every $(q+2+k)$-plane $F\subseteq T_x^{1,0}X$ with
\[
 N=(\Psi\wedge L_1\wedge\cdots\wedge L_{k-1})|_F
 \quad\text{and}\quad L=L_k|_F.
\]
Thus $Q_\Omega$ has signature $(1,d^2-1)$ at $x$ with the same bound
$q!/2$ for all choices of the~$L_i$.

By Proposition~\ref{prop:primitive}, the pairing
\[
  (\{\alpha\},\{\beta\})\longmapsto
  \int_X\Omega\wedge\alpha\wedge\beta
\]
on $H^{1,1}(X,\R)$ has signature $(1,h^{1,1}(X)-1)$, proving Definition~\ref{def:lorentzian}(ii).
\end{proof}

\medskip
\begin{proof}[Proof of Theorem~\ref{thm:basis}\textup{(ii)}]
\raisebox{1.2em}[0pt][0pt]{\pdfbookmark[2]{Proof of Theorem B(ii). The rational basis}{basis.rational}}%
We choose a \ka{} form $\omega$ on $X$ in a very ample class.
Since $\{\omega\}$ is integral, $\{\omega^q\}$ is rational and $\{\omega^q\}\neq 0$.
Since $\omega^q$ is harmonic and harmonic representatives vary
continuously with the class, \textup{(i)} gives an open neighbourhood
of $\{\omega^q\}$ consisting of Lorentzian classes.

We extend $\{\omega^q\}$ to a $\Q$-basis of $\Hdg^q(X,\Q)$ by the classes
of smooth real closed $(q,q)$-forms $\eta_2,\ldots,\eta_r$.
For a sufficiently small rational $t>0$ we set
\[
       \Psi_1=\omega^q,\qquad \Psi_i=\omega^q+t\eta_i
                                      \quad(2\le i\le r).
\]
Part~\textup{(i)} makes all these forms Lorentzian. Their classes
form a rational basis since
\[
 \{\eta_i\}=\frac{\{\Psi_i\}-\{\Psi_1\}}{t}.
\]
For $q=0$, connectedness gives $r=1$ and $\Psi_1=1$.
\end{proof}

\end{revision}

\section*{Use of generative AI}
\begingroup\small

\begin{revision}
We used OpenAI's frontier model to draft and simplify
the proof of Theorem~\ref{thm:basis}, the key step in establishing
Theorem~\ref{thm:main}.
\end{revision}

\endgroup


\clearpage
\begin{bibdiv}
\setlength{\parskip}{0pt}
\hypersetup{urlcolor=black,linkcolor=black}
\let\plainBibLabel\BibLabel
\renewcommand{\BibLabel}{\textcolor{cadmiumgreen}{\plainBibLabel}}
\begin{biblist}
\small\setlength{\itemsep}{4pt plus 1pt minus 1pt}
\bib{AB}{article}{
 author={Adiprasito, Karim},
 author={Babaee, Farhad},
 title={\href{https://arxiv.org/pdf/1711.02045\#page=12}{Convexity of complements of tropical varieties, and approximations of currents}},
 journal={Math. Ann.}, 
 volume={373},
 number={1\ndash 2},
 date={2019},
 pages={237\ndash 251},
}
\bib{AHK}{article}{
 author={Adiprasito, Karim},
 author={Huh, June},
 author={Katz, Eric},
 title={\href{https://web.math.princeton.edu/~huh/MatroidHodge.pdf}{Hodge theory for combinatorial geometries}},
 date={2018},
 journal={Ann. of Math. (2)}, 
 volume={188},
 number={2},
 pages={381\ndash 452},
}
\bib{Thesis}{thesis}{
 author={Babaee, Farhad},
 title={\href{https://theses.hal.science/tel-01136662/document\#page=41}{Complex Tropical Currents}},
 type={phd}, 
 organization={Universit\'e de Bordeaux and Universit\`a degli Studi di Padova},
 date={2014},
 label={Bab14},
}
\bib{DynTrop}{article}{
 author={Babaee, Farhad},
 title={\href{https://doi.org/10.1007/s12220-022-01105-9}{Dynamical tropicalisation}},
 journal={J. Geom. Anal.},
 volume={33},
 number={3},
 date={2023},
 pages={Art.~74},
}
\bib{BH17}{article}{
 author={Babaee, Farhad},
 author={Huh, June},
 title={\href{https://web.math.princeton.edu/~huh/TropicalCurrents.pdf}{A tropical approach to a generalized {H}odge conjecture for positive currents}},
 journal={Duke Math. J.}, 
 volume={166},
 number={14},
 date={2017},
 pages={2749\ndash 2813},
}
\bib{BH20}{article}{
 author={Br\"and\'en, Petter},
 author={Huh, June},
 title={\href{https://annals.math.princeton.edu/2020/192-3/p04}{Lorentzian polynomials}},
 journal={Ann. of Math. (2)}, 
 volume={192},
 number={3},
 date={2020},
 pages={821\ndash 891},
}
\bib{BL}{article}{
 author={Br\"and\'en, Petter},
 author={Leake, Jonathan},
 title={\href{https://doi.org/10.1017/fms.2025.10154}{Lorentzian polynomials on cones}},
 journal={Forum Math. Sigma},
 volume={14},
 date={2026},
 pages={Paper No. e16},
}
\bib{Dem82}{article}{
 author={Demailly, Jean-Pierre},
 title={\href{https://www-fourier.univ-grenoble-alpes.fr/~demailly/manuscripts/courant_extremal.pdf\#page=4}{Courants positifs extr\^emaux et conjecture de {H}odge}},
 journal={Invent. Math.},
 volume={69},
 number={3},
 date={1982},
 pages={347\ndash 374},
}
\bib{Dem}{unpublished}{
 author={Demailly, Jean-Pierre},
 title={\href{https://www-fourier.univ-grenoble-alpes.fr/~demailly/manuscripts/analmeth_book.pdf\#page=156}{Analytic Methods in Algebraic Geometry}},
 date={2011},
 label={Dem11},
 note={Online manuscript, \S14.E, Theorem~14.40 and
 \href{https://www-fourier.univ-grenoble-alpes.fr/~demailly/manuscripts/analmeth_book.pdf\#page=158}{Remark~14.43}},
}
\bib{Dem12}{unpublished}{
 author={Demailly, Jean-Pierre},
 title={\href{https://www-fourier.univ-grenoble-alpes.fr/~demailly/manuscripts/agbook.pdf\#page=136}{Complex Analytic and Differential Geometry}},
 date={2012},
 note={Institut Fourier, Grenoble, version of 21 June 2012},
}
\bib{Din12}{article}{
 author={Dinh, Tien-Cuong},
 title={\href{https://math.ac.vn/uploads/files/Bai2_Acta12_49_D-T-Cuong.pdf\#page=5}{Tits alternative for automorphism groups of compact {K}\"ahler manifolds}},
 journal={Acta Math. Vietnam.},
 volume={37},
 number={4},
 date={2012},
 pages={513\ndash 529},
}
\bib{DN}{article}{
 author={Dinh, Tien-Cuong},
 author={Nguy\^en, Vi\^et-Anh},
 title={\href{https://arxiv.org/pdf/math/0501449\#page=3}{The mixed {H}odge--{R}iemann bilinear relations for compact {K}\"ahler manifolds}},
 journal={Geom. Funct. Anal.},
 volume={16},
 number={4},
 date={2006},
 pages={838\ndash 849},
}
\bib{FS}{article}{
 author={Fulton, William},
 author={Sturmfels, Bernd},
 title={\href{https://arxiv.org/pdf/alg-geom/9403002\#page=6}{Intersection theory on toric varieties}},
 journal={Topology}, 
 volume={36},
 number={2},
 date={1997},
 pages={335\ndash 353},
}
\bib{HX}{unpublished}{
 author={Hu, Jiajun},
 author={Xiao, Jian},
 title={\href{https://arxiv.org/pdf/2505.06626\#page=10}{Positivity in the shadow of {H}odge index theorem}},
 date={2025},
 note={Preprint, arXiv:2505.06626},
}
\bib{RT}{article}{
 author={Ross, Julius},
 author={Toma, Matei},
 title={\href{https://arxiv.org/pdf/2202.13816\#page=19}{Hodge--Riemann relations for Schur classes in the linear and {K}\"ahler cases}},
 journal={Int. Math. Res. Not. IMRN},
 volume={year}, 
 date={2023},
 number={16},
 pages={13780\ndash 13816},
}
\bib{ST}{article}{
 author={Sturmfels, Bernd},
 author={Tevelev, Jenia},
 title={\href{https://arxiv.org/pdf/0704.3471\#page=9}{Elimination theory for tropical varieties}},
 journal={Math. Res. Lett.}, 
 volume={15},
 number={3},
 date={2008},
 pages={543\ndash 562},
}
\bib{Tev}{article}{
 author={Tevelev, Jenia},
 title={\href{https://arxiv.org/pdf/math/0412329\#page=3}{Compactifications of subvarieties of tori}},
 journal={Amer. J. Math.}, 
 volume={129},
 number={4},
 date={2007},
 pages={1087\ndash 1104},
}
\bib{Tim}{article}{
 author={Timorin, V. A.},
 title={\href{https://doi.org/10.1007/BF02463209}{The mixed {H}odge--{R}iemann bilinear relations in the linear situation}},
 journal={Funct. Anal. Appl.},
 volume={32},
 number={4},
 date={1998},
 pages={268\ndash 272},
}
\bib{Xiao}{unpublished}{
 author={Xiao, Jian},
 title={\href{https://arxiv.org/pdf/1811.05865\#page=5}{Mixed {H}odge--{R}iemann bilinear relations and $m$-positivity}},
 date={2018},
 note={Preprint, arXiv:1811.05865},
}
\end{biblist}
\end{bibdiv}
\end{document}